\documentclass[11pt]{article} 
\usepackage{amsmath,amsthm} 
\usepackage{amssymb,latexsym}
\usepackage[T1]{fontenc}
\usepackage{authblk}
\usepackage{xcolor}
\usepackage{lipsum}
\usepackage{hyperref}
\usepackage{lipsum} 
\usepackage{lineno}
\modulolinenumbers[1]
\begin{document}
	\newtheorem{theorem}{Theorem}[section]
	\newtheorem{question}{Question}[section]
	\newtheorem{thm}[theorem]{Theorem}
	\newtheorem{lem}[theorem]{Lemma}
	\newtheorem{eg}[theorem]{Example}
	\newtheorem{prop}[theorem]{Proposition}
	\newtheorem{cor}[theorem]{Corollary}
	\newtheorem{rem}[theorem]{Remark}
	\newtheorem{deff}[theorem]{Definition}
	\numberwithin{equation}{section}
	\title{Integral $S$-Primary Ideals and $S$-Dedekind Domains} 
	
	\author[a]{Tushar Singh}
	\author[b]{Sanjay Kumar Singh }
	\author[c]{Debadatta Behera}

	\affil[a]{\small Department of Mathematics, Motilal Nehru National Institute of Technology Allahabad, Prayagraj 211004, India \vskip0.01in E-mail: sjstusharsingh0019@gmail.com}
	\affil[b]{\small Department of Mathematics, Indian Institute of Science Education and Research, Bhopal-462066, India \vskip0.01in E-mail: sanjayks@iiserb.ac.in
	}
\affil[c]{Department of Mathematics, Indian Institute of Technology Delhi, Hauz Khas, New Delhi- 110016, India \vskip0.01in E-mail:devbehera06@gmail.com}
	
	
	\maketitle
	\hrule
	
	\begin{abstract}
		\noindent
	Motivated by \cite{ka25}, we introduce the notion of an \emph{integral $S$-primary ideal}, which extends the concept of integral primary ideals to the $S$-setting. We investigate its fundamental properties and establish several characterizations in terms of $S$-primary ideals and $S$-$n$-ideals. Furthermore, we examine the behavior of integral $S$-primary ideals under colon operations and $S$-reductions. We also obtain characterizations of $S$-fields and $S$-UN-rings in terms of integral $S$-primary ideals and establish an avoidance theorem for this class of ideals. Finally, we introduce the notion of an \emph{$S$-Dedekind domain} and prove that, in this setting, the notions of integral $S$-primary and $S$-prime ideals coincide for ideals disjoint from $S$.
	\end{abstract}
	\hrule
	\section{Introduction}
	The topic of integral closure has been thoroughly explored since the $19^{th}$ century and has been essential to algebraic geometry and number theory; see \cite{cl06}. Let $I$ be an ideal of a ring $R$. Recall that an element $r\in R$ is said to be \emph{integral over $I$} if there exist a positive integer $n$ and elements $a_i\in I^i$ $(1\leq i\leq n)$ such that $r^n+a_1r^{n-1}+a_2r^{n-2}+\cdots+a_{n-1}r+a_n=0$. The set of all elements of $R$ which are integral over $I$ is called the \textit{integral closure} of $I$, denoted by $\overline{I}$, and it is an ideal of $R$. If $\overline{I}=I$, then $I$ is said to be \textit{integrally closed}.

	In 2016, C\u{a}lug\u{a}reanu introduced and studied $UN$-rings. According to \cite[Proposition 2(3)]{Gr15}, a commutative ring $R$ is a $UN$-ring if and only if its nilradical is the unique maximal ideal of $R$. Subsequently, in 2017, Tekir \cite{ut25} \textit{et al.} introduced the notion of $n$-ideals, a special class of $r$-ideals \cite{rm15}, and characterized $UN$-rings in terms of $n$-ideals. Recall that a proper ideal $I$ of $R$ is called an \emph{$n$-ideal} if, whenever $a,b\in R$ satisfy $ab\in I$ and $a\notin\sqrt{(0)}$, then $b\in I$. 
	\vskip0.1cm	
	Recently, Alhazmy \cite{ka25} \emph{et al.} introduced the notion of an integral primary ideal as an intermediate class between prime and primary ideals and established several characterizations of important classes of rings, including UN-rings, von Neumann regular rings, and fields, in terms of integral primary ideals. They also obtained an integral primary avoidance theorem and investigated the behavior of integral primary ideals under localization and homomorphic images.
	\noindent
	However, since Anderson and Dumitrescu introduced $S$-Noetherian rings, the theory of $S$-versions of classical ring-theoretic concepts has attracted considerable attention (see \cite{ad02}). This has led to the development of several important notions, including $S$-prime ideals \cite{ah20}, $S$-$n$-ideals \cite{ha23}, $S$-primary ideals \cite{me22}, $S$-radical \cite{ut25}, $S$-primary decomposition \cite{ts24}, $S$-integral domain \cite{ts26}, $S$-$J$-Noetherian rings \cite{sst26} and $S$-fields \cite{ed20}, which naturally generalize their classical counterparts with respect to a multiplicative closed subset $S$ of a ring. For further details, readers are referred to the survey article \cite{ts23}.
	
	Motivated by these developments, we introduce the notion of an \emph{integral $S$-primary ideal} (see Definition \ref{in}), which extends the concept of an integral primary ideal to the $S$-setting. This notion naturally combines the ideas of integral closure and $S$-primary ideals, providing a broader framework for investigating ideal-theoretic properties relative to a multiplicative  closed subset. We establish several characterizations of integral $S$-primary ideals and explore their relationships with $S$-primary ideals and $S$-$n$-ideals (see Theorem \ref{i7}). Furthermore, we investigate their behavior with respect to colon ideals and $S$-reductions, illustrating how this new class fits naturally into the existing theory of $S$-versions in commutative algebra (see Theorem \ref{i8} and Proposition \ref{i6}). Furthermore, we obtain new characterizations of several important classes of rings, including $S$-fields and $S$-UN-rings, in terms of integral $S$-primary ideals (see Proposition \ref{field} and Theorem \ref{un1}). As an application, we establish an integral primary avoidance theorem in the $S$-setting (see Theorem~\ref{thm:s-int-prim-avoid}), thereby extending the
	corresponding classical result to the framework of multiplicative  closed subsets. In the final section, we introduce the concept of an
	$S$-Dedekind domain and prove that, in an $S$-Dedekind domain, the classes of integral $S$-primary ideals and $S$-prime ideals coincide (see Theorem~\ref{prop:S-dedekind-integral-S-primary}).
	\vskip0.3cm
	\noindent
	\textbf{Notations:} This paper $R$ denotes commutative with identity, where $S$ is the multiplicative closed subset of $R$ and $0\notin S$.
	
	\section{Main Results}
	We begin by introducing the notion of an \emph{integral $S$-primary ideal} and investigating its fundamental properties. We first recall some basic facts about the integral closure of ideals. Let $R$ be a ring and let $I$ be an ideal of $R$. The \emph{integral closure} of $I$, denoted by $\overline{I}$, satisfies $I \subseteq \overline{I} \subseteq \sqrt{I}
	\quad\text{and}\quad \sqrt{(0)} \subseteq \overline{I}$. Moreover, if $I$ and $J$ are ideals of $R$ with $I \subseteq J$, then $\overline{I} \subseteq \overline{J}$. For further details on integral closures of ideals, we refer the reader to \cite{cl06}.
	
	\begin{deff}\label{in}
		A proper ideal $I$ of $R$ with $I \cap S = \emptyset$ is called an \textit{integral $S$-primary ideal} if for all $a, b \in R$ with $ab \in I$, there exists $s \in S$ such that either $sa \in I$ or $sb \in \overline{I}$.
	\end{deff}
\textbf{Note:} The notions of integral $S$-primary ideal and integral primary ideal coincide when $S=\{1\}$. However, they may differ when $S\neq\{1\}$, as demonstrated by the following examples.
	\begin{eg}
		Let $R=\mathbb{Z}_{12}$, $S=\{1,4\}$ and $I=(6)=\{0,6\}$. 
		Clearly, $I\cap S=\emptyset$. Moreover, $\overline{I}=(6)$. Since $I$ satisfies $I^2=(0)$, an element $x\in R$ is integral over $I$ if and only if there exist $n\ge1$ and $a_1\in I$ such that $x^n+a_1x^{n-1}=0$. A direct computation shows that only $0$ and $6$ satisfy this equation. Hence, $\overline{I}=\{0, 6\}=I$. As $2.3\in I$, but niether $2\in I$ nor $3\in \overline{I}=I$. Thus $I$ is not integral primary ideal. For every $a,b\in R$ with $ab\in I$, one verifies that there exists $s=4\in S$ such that either $sa\in I$ or $sb\in\overline{I}$. Hence, $I$ is an integral $S$-primary ideal of $R$. However, $I$ is not an integral primary ideal.
	\end{eg}

	\begin{eg}
		Let $R=\mathbb{Z}_{12}$, $S=\{1,4\}$ and $I=(6)=\{0,6\}$. Clearly,
		$I\cap S=\emptyset$. Since $I^2=(0)$, every element integral over $I$ satisfies an equation of the form $x^n+a_1x^{n-1}=0,\qquad a_1\in I$. A direct computation shows that only $0$ and $6$ satisfy this equation. Hence,	$\overline{I}=I=(6)$. Moreover, $I$ is not an integral primary ideal since $2\cdot3=6\in I$, while $2\notin I$ and $3\notin\overline{I}$. Now let $a,b\in R$ with $ab\in I$. If $ab=6$, then, without loss of generality, $a=2u$ and $b=3v$ for some $u,v\in R$. Taking $s=4\in S$, we obtain $sb=4(3v)=12v=0\in\overline{I}$. If $ab=0$, then either $a=2u$ and $b=6v$, or $a=6u$ and $b=2v$, or $a=4u$ and $b=3v$, or $a=3u$ and $b=4v$. In each case, taking $s=4\in S$, we have either $sa=0\in I$ or $sb=0\in\overline{I}$. Therefore, for every $a,b\in R$ with $ab\in I$, there exists $s=4\in S$ such that either $sa\in I$ or $sb\in\overline{I}$. Hence, $I$ is an integral $S$-primary ideal of $R$.
	\end{eg}
	
	\begin{deff}\cite[Definition 2.1]{ut25}
		Let $S\subseteq R$ be a multiplicative set and $I$ be an ideal of $R$. Then the $S$-radical of $I$ is defined by
		$$\sqrt[S]{I} = \{a \in R \mid sa^n \in I \text{ for some } s \in S \text{ and } n \in \mathbb{N}\}. 
		$$ Further,  $I$ is said to be an $S$-radical ideal if $\sqrt[S]{I} =I$.
	\end{deff}
\noindent
 As recalled in \cite{ah20}, an ideal \(P\) of a ring \(R\) satisfying \(P\cap S=\emptyset\) is called an \(S\)-prime ideal if there exists an element \(s\in S\) such that, for all \(a,b\in R\) with \(ab\in P\), either \(sa\in P\) or \(sb\in P\). Similarly, following \cite{me22}, a proper ideal \(Q\) of \(R\) satisfying \(Q\cap S=\emptyset\) is called an \(S\)-primary ideal if there exists an element \(s\in S\) such that, for all \(a,b\in R\) with \(ab\in Q\), either \(sa\in Q\) or \(sb\in\sqrt{Q}\). In the following result, we characterize integral \(S\)-primary ideals in terms of \(S\)-primary ideals.
%
%

	
\begin{prop}\label{i1}
	Let $R$ be a ring, $S\subseteq R$ be a multiplicative 
	set, and $I$ a proper ideal of $R$ such that $I\cap S=\emptyset$. Then the following statements hold:
	\begin{enumerate}
		\item If $I$ is an integral $S$-primary ideal, then for every
		$x\in\sqrt[S]{I}$, there exists $u_x\in S$ such that $u_xx\in\overline I$.
		
		\item Conversely, if $I$ is an $S$-primary ideal and there
		exists a fixed element $u\in S$ such that $u\sqrt[S]{I}\subseteq\overline I$, then $I$ is an integral $S$-primary ideal.
	\end{enumerate}
\end{prop}

\begin{proof}
	(1) Suppose that $I$ is an integral $S$-primary ideal.
	Let $x\in\sqrt[S]{I}$. Then there exist $t\in S$ and
	$n\geq 1$ such that	$tx^n\in I$. Choose the smallest positive integer $n$ for which there exists an element $t\in S$ satisfying this condition. If $n=1$, then $tx\in I\subseteq\overline I$, and the
	required assertion follows by taking $u_x=t$. Now suppose that $n>1$. Since $x^{n-1}(tx)=tx^n\in I$ and $I$ is integral $S$-primary, there exists $s\in S$ such that either $sx^{n-1}\in I$ or
	$stx\in\overline I$. The first possibility contradicts the minimality of $n$. Therefore, $stx\in\overline I$. Taking $u_x=st\in S$, we obtain the desired conclusion.
	
	(2) Conversely, suppose that $I$ is an $S$-primary ideal
	and there exists a fixed element $u\in S$ such that $u\sqrt[S]{I}\subseteq\overline I$. Let $a,b\in R$ be such that $ab\in I$. Since $I$ is an $S$-primary ideal, there exists $t\in S$
	such that either $ta\in I$ or
	$tb\in\sqrt I$. If $ta\in I$, the required condition is satisfied.
	Otherwise, since $\sqrt I\subseteq\sqrt[S]{I}$, we have $tb\in\sqrt[S]{I}$. It follows that $utb\in u\sqrt[S]{I}\subseteq\overline I$. Since $ut\in S$, the integral $S$-primary condition is satisfied. Hence $I$ is an integral $S$-primary ideal.
\end{proof}

The following corollary is an immediate consequence of Proposition~\ref{i1}, demonstrating that the integrally closed condition ensures that an $S$-primary ideal is $S$-prime.

\begin{cor}
	Let $I$ be a proper ideal of a ring $R$ such that
	$I\cap S=\emptyset$. Suppose that $I$ is an integrally
	closed $S$-primary ideal and there exists a fixed element
	$u\in S$ such that $u\sqrt[S]{I}\subseteq\overline I$. Then $I$ is an $S$-prime ideal.
\end{cor}
\begin{proof}
	By Proposition~\ref{i1}, $I$ is an integral $S$-primary ideal. Furthermore, since $I$ is integrally closed, $\overline I=I$. Thus, $I$ is an $S$-prime ideal.
\end{proof}

	\begin{deff}\cite[Definition 1]{ha23}\label{i2}
		Let $I$ be an ideal of $R$ disjoint from $S$. Then $I$  is called an \textit{$S$-$n$-ideal} of $R$ if there exists a fixed $s \in S$ such that for all $a, b \in R$, if $ab \in I$ and $sa \notin \sqrt{0}$, then $sb \in I$. This fixed element $s \in S$ is called an \textit{$S$-element }of $I$.
	\end{deff}
	\noindent
	Next, we give the relationship between $S$-$n$-ideals and integral $S$-primary ideals of a ring.
	
\begin{prop}\label{i7}
	 If $I$ is an $S$-$n$-ideal of $R$, then $I$ is an integral $S$-primary ideal of $R$ and $tI\subseteq\sqrt{0}$ for some $t\in S$.
\end{prop}

	\begin{proof}
		Suppose that $I$ is an $S$-$n$-ideal of $R$. By Definition \ref{i2}, there exists a fixed element $s\in S$ such that, for all $a,b\in R$ with $ab\in I$, if $sa\notin\sqrt{0}$, then $sb\in I$. We first show that $I$ is an integral $S$-primary ideal. Let $a,b\in R$ be such that $ab\in I$. If $sb\notin\sqrt{0}$, then, by applying the $S$-$n$-ideal condition to the pair $(b,a)$, we obtain $sa\in I$. Otherwise, $sb\in\sqrt{0}\subseteq\overline{I}$. Thus, in either case, we have $sa\in I$ or $sb\in\overline{I}$. Hence, $I$ is an integral $S$-primary ideal of $R$. Moreover, by \cite[Proposition~1]{ha23}, there exists $t\in S$ such that $tI\subseteq\sqrt{0}$. This completes the proof.
	\end{proof}

	\begin{deff}\cite{fm69} Let $I$ and $J$ be two ideals of $R$. 
		\begin{enumerate}
			\item  Then the \textit{colon ideal} of $I$ by $J$ is defined as $(I : J) = \{ r \in R \mid rJ \subseteq I \}$.
			\item In particular, if $x \in R$, then the colon ideal of $I$ by $x$ is defined as $(I : x) = \{ r \in R \mid rx \in I \}$.
		\end{enumerate}
	\end{deff}


	\begin{thm}\label{i8}
		Let $R$ be a Noetherian ring and let $I$ be a proper ideal of $R$ such that $I\cap S=\emptyset$. Then the following statements are equivalent:
		\begin{enumerate}
			\item $I$ is an integral $S$-primary ideal of $R$.
			\item For every $b\in R$, either there exists $s\in S$ such that $sb\in\overline{I}$, or there exists $t\in S$ such that $t(I:b)\subseteq I$.
			\item For every ideal $J$ of $R$ and every $b\in R$ such that $bJ\subseteq I$, there exists $s\in S$ such that either $sJ\subseteq I$ or $sb\in\overline{I}$.
			\item For any ideals $J$ and $K$ of $R$ with $JK\subseteq I$, there exists $s\in S$ such that either $sJ\subseteq I$ or $sK\subseteq\overline{I}$.
		\end{enumerate}
	\end{thm}
	
	\begin{proof}
		$(1)\Rightarrow(2)$ Suppose that $I$ is an integral $S$-primary ideal of $R$. Let $b\in R$. If there exists $s\in S$ such that $sb\in\overline{I}$, then the required condition holds. Otherwise, $sb\notin\overline{I}$ for every $s\in S$. Since $R$ is Noetherian, the ideal $(I:b)$ is finitely generated. Let $(I:b)=(a_1,\ldots,a_n)$. Since $a_i b\in I$ for each $i=1,\ldots,n$ and $I$ is an integral $S$-primary ideal, there exists $s_i\in S$ such that either $s_i a_i\in I$ or $s_i b\in\overline{I}$. By our assumption, $s_i b\notin\overline{I}$ for every $i$. Hence, $s_i a_i\in I$ for each $i=1,\ldots,n$. Taking $t=s_1s_2\cdots s_n\in S$, we obtain $ta_i\in I$ for every $i=1,\ldots,n$. Consequently, $t(I:b)\subseteq I$. Thus, (2) holds.
		
		\noindent
		$(2)\Rightarrow(3)$ Let $J$ be an ideal of $R$ and $b\in R$ such that $bJ\subseteq I$. If there exists $s\in S$ such that $sb\in\overline{I}$, then the required conclusion follows. Otherwise, $sb\notin\overline{I}$ for every $s\in S$. By (2), there exists $t\in S$ such that $t(I:b)\subseteq I$. Since $bJ\subseteq I$, we have $J\subseteq(I:b)$. Therefore, $tJ\subseteq I$. Hence, (3) holds.
		
		\noindent
		$(3)\Rightarrow(4)$ Let $J$ and $K$ be ideals of $R$ such that $JK\subseteq I$. Since $R$ is Noetherian, the ideal $K$ is finitely generated. Let $K=(b_1,\ldots,b_n)$. For each $i=1,\ldots,n$, we have $b_iJ\subseteq I$. By (3), there exists $s_i\in S$ such that either $s_iJ\subseteq I$ or $s_i b_i\in\overline{I}$. If $s_iJ\subseteq I$ for some $i$, then the required conclusion follows immediately. Otherwise, $s_i b_i\in\overline{I}$ for every $i=1,\ldots,n$. Taking $s=s_1s_2\cdots s_n\in S$, we obtain $sb_i\in\overline{I}$ for every $i=1,\ldots,n$. Since $\overline{I}$ is an ideal, it follows that $sK\subseteq\overline{I}$. Hence, (4) holds.
		
		\noindent
		$(4)\Rightarrow(1)$ Let $a,b\in R$ be such that $ab\in I$. Taking $J=(a)$ and $K=(b)$, we have $JK\subseteq I$. By (4), there exists $s\in S$ such that either $sJ\subseteq I$ or $sK\subseteq\overline{I}$. Consequently, either $sa\in I$ or $sb\in\overline{I}$. Hence, $I$ is an integral $S$-primary ideal of $R$.
	\end{proof}

The following theorem provides several equivalent characterizations of integral $S$-primary ideals in Noetherian rings, in terms of colon ideals and ideal multiplication.

	\begin{thm}\label{i3}
		Let $I$ be a proper ideal of a Noetherian ring $R$ with $I \cap S =\emptyset$. Then the following statements are equivalent:
		\begin{enumerate}
			\item $I$ is an integral $S$-primary ideal of $R$.
			\item For every $b \in R$ and $s \in S$ with $sb \notin \overline{I}$, we have $s(I:b) \subseteq I \subseteq (I:b)$.
			
			\item For any ideal $J$ of $R$ and $b \in R$ with $bJ \subseteq I$, there exists $s \in S$ such that either $sJ \subseteq I$ or $sb \in \overline{I}$.
			\item For any ideals $J$ and  $K$ of $R$ with $JK \subseteq I$. If $K$ is finitely geneated, then there exists $s \in S$ such that either $sJ \subseteq I$ or $sK \subseteq \overline{I}$.
		\end{enumerate}
	\end{thm}
	
	\begin{proof}
		$(1) \Rightarrow (2)$. Let $a\in (I:b)$ with $sb \notin\overline{I}$ for all $s\in S$. Then $ab \in I$. As $I$ is an integral $S$-primary ideal and $sb \notin\overline{I}$, we get $sa\in I$, and so $s(I : b) \subseteq I\subseteq (I:b)$.\\
		\noindent
		$(2)\Rightarrow (3)$. Let $J$ be an ideal of $R$ and $sb\in R \setminus\overline{I}$ for all $s\in S$ with $bJ \subseteq I$. Then $J\subseteq (I:b)$, $sJ\subseteq s(I : b)\subseteq I$ by (2), as required.\\
		\noindent
		$(3)\Rightarrow (4)$. Let $J$ and $K$ be ideals of $R$ such that $JK \subseteq I$ and $sK\nsubseteq \overline{I}$ for all $s\in S$. Since $K$ is finitely generated, say $K=(k_1,\dots,k_n)$. For each $k_i$ $(1\leq i\leq n)$, there exists $s_{i}\in S$ such that  $s_{i}k_{i}\notin\overline{I}$. Put $s=\prod_{i=1}^{n}s_{i}$ and $k=\prod_{i=1}^{n}k_{i}$. Then $kJ\subseteq I$ and $sk\notin \overline{I}$ by (3), $sJ\subseteq I$.\\
		\noindent
		$(4) \Rightarrow (1)$. Let $a,b \in R$ with $ab \in I$, and assume $sb\notin \overline{I}$ for all $s \in S$. Set $J=(a)$ and $K=(b)$. Then  $JK \subseteq I$. By (4), there exists  $s \in S$ such that either $sJ \subseteq I$  or $sK \subseteq \overline{I}$. Since $sK \nsubseteq \overline{I}$, it follows that  $sJ \subseteq I$. Hence $sa \in I$.  Therefore $I$ is an integral $S$-primary ideal.
		
	\end{proof}
	
	\begin{prop}\label{i6}
		Let $I$ be an integral $S$-primary ideal and $J$ be an ideal of $R$ such that $sJ \nsubseteq I$ for all $s\in S$. Then $(I : J)$ is an integral $S$-primary ideal of $R$.
	\end{prop}
	
	\begin{proof}
		Suppose that $(I:J)\cap S \neq \emptyset$. Then there exists $s \in S$ such that $sJ \subseteq I$, which is a contradiction since $sJ \nsubseteq I$ for all $s \in S$. Hence $(I:J)\cap S = \emptyset$. Now, let $ab \in (I:J)$ with $sb \notin \overline{(I:J)}$ for all $s \in S$. Then $(aJ)b \subseteq I$. Since $I$ is an integral $S$-primary ideal, there exists $s \in S$ such that either $s(aJ) \subseteq I$ or $sb \in \overline{I}$. If $sb \in \overline{I}$, then $sb \in \overline{(I:J)}$ because $I \subseteq (I:J)$. Thus the only possibility is $s(aJ) \subseteq I$, which implies $sa \in (I:J)$. 
	\end{proof}
	\begin{deff}\cite[Definition 2.2]{ed20}\label{smax}
		An ideal $I\subseteq R$ (disjoint from $S$) is called as an $S$-maximal ideal if there exists $s\in S$ such that for any ideal $J$ of $R$ with $I\subseteq J$, then either $sJ \subseteq I$ or $J\cap S\neq\emptyset$.
	\end{deff}
	It is evident that every maximal ideal of $R$ qualifies as an $S$-maximal ideal for any multiplicative  closed set $S$ in $R$. However, the converse does not hold (see \cite[Example 3.2]{ts26}).

\begin{prop}
	Let $I$ be an ideal of $R$. If $\overline{I}=M$ for some $S$-maximal ideal $M$ of $R$, then $I$ is an integral $S$-primary ideal of $R$.
\end{prop}

\begin{proof}
	Let $a,b\in R$ with $ab\in I$. Since $I\subseteq\overline{I}=M$ and $M$ is $S$-prime, there exists $s\in S$ such that either $sa\in M=\overline{I}$ or $sb\in M=\overline{I}$. Suppose that $sb\notin\overline{I}$ for all $s\in S$. Then $sa\in\overline{I}$, and hence $sa\in\sqrt{I}$. Thus, $I$ is an $S$-primary ideal. Moreover, since $M=\overline{I}\subseteq\sqrt{I}\subseteq\sqrt[S]{I}$, and
	$M$ is an $S$-maximal ideal with $\sqrt[S]{I}\cap S=\varnothing$, 
	there exists $u\in S$ such that $u\sqrt[S]{I}\subseteq M=\overline{I}$. By Proposition~\ref{i1}, it follows that $I$ is an integral $S$-primary ideal.
\end{proof}
	\begin{deff}\cite[Definition 9]{ed20}\label{sfield}
		A ring $R$ is said to be an $S$-field if the zero ideal $(0)$ is an $S$-maximal ideal of $R$.
	\end{deff}
	Every field is an $S$-field; however, the converse does not necessarily hold.
	\begin{eg}\cite[Example 3.6]{ts26}\label{zmn}
		Consider the ring $R=\mathbb{Z}_{mn}$, and let $S=\{\bar{m}^{i}\hspace{0.1cm}|\hspace{0.1cm}i\in\mathbb{N}\cup\{0\}\}$ be a multiplicative  closed subset of $R$, where $m$, $n$ are distinct prime numbers. The proper ideals of $R$ are $I_1=m\mathbb{Z}_{mn}$ and $I_2=n\mathbb{Z}_{mn}$. As zero ideal $(\bar{0})\subseteq I_1$ and $I_{1}\cap S\neq\emptyset$, and $(\bar{0})\subseteq I_2$, then for $s=\bar{m}\in S,$ $sI_{2}\subseteq (\bar{0})$. Then $(\bar{0})$ is an $S$-maximal ideal but not a maximal. Thus $R$ is an $S$-field but not a field.
	\end{eg}
	\begin{deff}\cite[Definition 3.7]{ts26}\label{sprop}
		An ideal $I\subseteq R$ is said to be an $S$-proper ideal if $I\cap S = \emptyset$ and $sI\neq 0$ for all $s\in S.$ 
	\end{deff} 
	\noindent
	Observe that every $S$-proper ideal is a proper ideal, but a proper ideal of $R$ need not be an $S$-proper ideal. For instance, in Example \ref{zmn}, the ideal $I_1=m\mathbb{Z}_{mn}$ is a proper ideal but not an $S$-proper ideal since $S\cap I_1\neq \emptyset$. Next, we give a new characterization for $S$-fields in terms of integral $S$-primary ideals.
	
	%
	
	\begin{prop}\label{field}
		Let $R$ be a ring, $S\subseteq R$ be a multiplicative set with $Z(R)\cap S=\emptyset$, where $Z(R)$ denotes the set of zero-divisors of ring $R$. Then $(0)$ is the only integral $S$-primary ideal of $R$ if and only if $R$ is an $S$-field.
	\end{prop}
	\begin{proof}
		Assume that $(0)$ is the only integral $S$-primary ideal of $R$. Since every $S$-prime ideal is integral $S$-primary, we must have $(0)$ as the unique $S$-prime ideal. By \cite[Proposition 10]{ed20}, every $S$-maximal ideal is $S$-prime, hence $(0)$ is also the unique $S$-maximal ideal. Thus, $R$ is an $S$-field. Conversely, suppose $R$ is an $S$-field and let $I$ be a nonzero integral $S$-primary ideal. By \cite[Proposition 3.8.]{ts26}, the absence of $S$-proper ideals forces $sI=0$ for some $s \in S$, since $I \cap S=\emptyset$ and $(0)$ is an $S$-maximal ideal of $R$. Hence $I=(0)$, contradicting $I \neq 0$. Therefore, the only integral $S$-primary ideal of $R$ is $(0)$.
	\end{proof}

\section{$S$-\textbf{Integral Primary Avoidance}}

In order to introduce the $S$-version of a UN-ring, we begin by recalling the definition of the $S$-nil radical of a commutative ring $R$, which provides the necessary algebraic framework for our subsequent definition.
	
	\begin{deff}\cite[Definition 2.17(2)]{ts25}
		Let $R$ be a commutative ring and $S \subseteq R$ a multiplicative  closed set. The \textit{$S$-nil radical} of $R$ is defined by
		\[
		\sqrt[S]{0}=\{\,x \in R \mid \text{there exist } s \in S \text{ and } n \in \mathbb{N} \text{ such that } sx^n=0 \,\}
		\]
		and is denoted by $\mathrm{Nil}_{S}(R)$.
	\end{deff}
	
	\begin{deff}
		Let $R$ be a commutative ring and $S \subseteq R$ be a multiplicative  closed set. We say that $R$ is an \textit{$S$-UN-ring} if $R$ has a unique maximal ideal $M$ such that $M \cap S = \emptyset$ and $Nil_{S}(R)=M$.
	\end{deff}
	\begin{deff}\cite[Definition 3.1]{ut25}
		Let $R$ be a ring, $S\subseteq R$ be a multiplicative closed set and $I$ be a proper ideal of $R$ disjoint with $S$. Then $I$ is called a \emph{strongly $S$-$n$-ideal} if for $a,b \in R$, $ab \in I$ and $a \notin I$ imply $b \in \sqrt[S]{0}$.
	\end{deff}
	\begin{lem}\label{i4}
		Every ideal of an $S$-UN ring which is disjoint from $S$ is a strongly $S$-$n$-ideal.
	\end{lem}
	
	\begin{proof}
		Let $R$ be an $S$-UN ring and let $I$ be an ideal of $R$ such that $I \cap S = \emptyset$. Then there exists a unique maximal ideal $M$ of $R$ such that $\mathrm{Nil}_S(R) = M$. Since $I \cap S = \emptyset$, we have $I \subseteq M$. Let $a,b \in R$ such that $ab \in I$ and $a \notin I$. Then $ab \in I \subseteq M$. Assume that $b \notin \sqrt[S]{0} = M$. This implies that $b$ is a unit in $R$. Hence $a = (ab)b^{-1} \in I$, which contradicts the assumption that $a \notin I$. Therefore $b \in M = \sqrt[S]{0}$. This shows that whenever $ab \in I$ and $a \notin I$, we have $b \in \sqrt[S]{0}$. Hence $I$ is a strongly $S$-$n$-ideal.
	\end{proof}
	
	\begin{lem}\label{i5}
		Every strongly $S$-$n$-ideal of $R$ which is disjoint from $S$ is an integral $S$-primary ideal of $R$.
	\end{lem}
	
	\begin{proof}
		Let $I$ be a strongly $S$-$n$-ideal of $R$ with $I \cap S = \emptyset$. Let $a,b \in R$ such that $ab \in I$. If $a \in I$, then for any $s \in S$, we have $sa \in I$. Assume that $a \notin I$. Since $I$ is a strongly $S$-$n$-ideal and $ab \in I$, it follows that $b \in \sqrt[S]{0}$. Thus there exist $s \in S$ and $n \in \mathbb{N}$ such that $s b^n = 0$. Set $x = sb$. Then $x^n = 0$, so $x$ satisfies the equation $x^n + 0\cdot x^{n-1} + \cdots + 0 = 0$, where all coefficients lie in $I^i$. Hence $sb \in \overline{I}$. Hence $I$ is an integral $S$-primary ideal.
	\end{proof}
	

	\begin{deff}\label{r}
		Let $R$ be a commutative ring,  $S\subseteq R$ be
		a multiplicative set. Let $J\subseteq I$
		be ideals of $R$. We say that $J$ is an
		$S$-reduction of $I$ if there exist $s\in S$
		and an integer $n\geq 0$ such that $sI^{n+1}\subseteq JI^n$.
	\end{deff}

	\begin{lem}
		Let $R$ be a commutative ring, $S \subseteq R$ a multiplicative  closed set, and $J \subseteq I$ ideals of $R$. If $J$ is an $S$-reduction of $I$, then there exist $s \in S$ and $n \ge 0$ such that for all $m \ge 1$, $s I^{m+n} \subseteq J^m$.
	\end{lem}
	
	\begin{proof}
		Since $J$ is an $S$-reduction of $I$, there exist $s \in S$ and $n \ge 0$ such that $s I^{n+1} \subseteq J I^n$. We prove by induction on $m \ge 1$ that $s I^{m+n} \subseteq J^m$. For $m=1$, $s I^{n+1} \subseteq J I^n \subseteq J$. Assume that $s I^{m+n} \subseteq J^m$ for some $m \ge 1$. Then $s I^{m+n+1} \subseteq J I^{m+n}$. Using the induction hypothesis, $s I^{m+n+1} \subseteq J J^m = J^{m+1}$. Hence $s I^{(m+1)+n} \subseteq J^{m+1}$.
	\end{proof}

	\begin{lem}\label{l}
		Let $R$ be a commutative ring, $S \subseteq R$ be a multiplicative  closed set, and $J \subseteq I$ ideals of $R$. Suppose that $I$ is finitely generated and $I \cap S = \emptyset$. Then $J$ is an $S$-reduction of $I$ if there exists $s \in S$ such that $sI \subseteq \overline{J}$.
	\end{lem}
	
	\begin{proof}
		Assume that there exists $s\in S$ such that $sI\subseteq \overline{J}$. Let $I=(x_1,\dots,x_m)$. Then $sx_i\in \overline{J}$ for each $i=1,\dots,m$. By definition of integral closure, for each $i$ there exists $k_i\in\mathbb{N}$ such that $(sx_i)^{k_i}+a_{i1}(sx_i)^{k_i-1}+\cdots+a_{ik_i}=0$, where $a_{ij}\in J^j$. Let $k=\max\{k_1,\dots,k_m\}$. Then for each $i$ we have $(sx_i)^k \in J(sx_i)^{k-1}+J^2(sx_i)^{k-2}+\cdots+J^k$. Since $x_i\in I$, we have $(sx_i)^{k-j}\in I^{k-j}$, and since $J\subseteq I$, we have $J^j\subseteq JI^{j-1}$ for all $j\ge 1$. Hence $J^j(sx_i)^{k-j}\subseteq JI^{j-1}I^{k-j}=JI^{k-1}$. Therefore each term lies in $JI^{k-1}$, and so $(sx_i)^k\in JI^{k-1}$. Thus $s^k x_i^k\in JI^{k-1}$ for all $i=1,\dots,m$. Let $n\ge k$. Then $s^k x_i^k I^{n-k}\subseteq JI^{n-1}$ for each $i$. Since $I=(x_1,\dots,x_m)$, it follows that $s^k I^n\subseteq JI^{n-1}$ for all $n\ge k$. Hence $s^k I^{n+1}\subseteq JI^n$ for some $n\in\mathbb{N}$, and therefore $J$ is an $S$-reduction of $I$.
	\end{proof}
	
	\begin{theorem}\label{un1}
		Let $R$ be a commutative ring, $S \subseteq R$ be a multiplicative closed set. Then the following statements are equivalent:
		\begin{enumerate}
			\item Every nonzero proper ideal $I$ of $R$ with $I \cap S = \emptyset$ is an integral $S$-primary ideal.
			\item Either $R$ is an $S$-UN-ring, that is, $R$ has a unique maximal ideal $M$ with $M \cap S = \emptyset$ and $\mathrm{Nil}_S(R)=M$, or $R \cong k_1 \times k_2$, where $k_1$ and $k_2$ are fields.
		\end{enumerate}
	\end{theorem}
	
	\begin{proof}
		$(1)\Rightarrow(2)$ Assume that every nonzero proper ideal $I$ of $R$ with $I \cap S=\emptyset$ is an integral $S$-primary ideal. Let $M$ be a maximal ideal of $R$ such that $M \cap S=\emptyset$. If $M=(0)$, then $R$ is a field. So assume $M\neq(0)$ and let $0\neq x\in M$. If $x^2=0$, then $x\in \mathrm{Nil}_S(R)$. Suppose $x^2\neq 0$. Then $(x)^{2}$ is a nonzero proper ideal with $(x)^{2}\cap S=\emptyset$, hence it is an integral $S$-primary ideal. By Proposition \ref{i1}, there exists $s\in S$ such that $s\sqrt[S]{(x)^{2}}\subseteq \overline{(x)^{2}}$. Since $x \in \sqrt[S]{(x)^{2}}$, it follows that $sx \in \overline{(x)^{2}}$. Hence $s(x)\subseteq \overline{(x)^{2}}$, and therefore $(x)^{2}$ is an $S$-reduction of $(x)$, by Lemma \ref{l}. By Definition~\ref{r}, there exist $s\in S$ and $n\in\mathbb{N}$ such that $s(x)^{n+1}\subseteq (x)^{2}(x)^n=(x)^{n+2}$. Thus $s(x)^{n+1}\subseteq (x)(x)^{n+1}$, and $(x)^{n+1}$ is finitely generated $R$-module. Then, by the $S$-version of Nakayama's lemma \cite[Lemma 2.1]{ah2020}, there exist $t\in S$ and $a\in (x)$ such that $(t+a)(x)^{n+1}=0$. Since $a\in (x)\subseteq M$ and $t\notin M$, we have $t+a\notin M$, hence $(x)^{n+1}=0$. Therefore $x$ is nilpotent, so $x\in \mathrm{Nil}_S(R)$. Thus $M\subseteq \mathrm{Nil}_S(R)$.
		
		Conversely, let $x\in \mathrm{Nil}_S(R)$. Then $sx^n=0$ for some $s\in S$ and $n\in\mathbb{N}$. Since $s\notin M$, it follows that $x^n\in M$, and hence $x\in M$. Thus $\mathrm{Nil}_S(R)=M$. Now suppose that $R$ is not an $S$-UN-ring. Then there exist distinct maximal ideals $M_1\neq M_2$ with $M_i\cap S=\emptyset$. Let $M' = M_1 \cap M_2$. Assume that $M' \neq (0)$. Then $M'$ is a nonzero proper ideal with $M' \cap S = \emptyset$, hence it is an integral $S$-primary ideal. By \cite[Proposition 2.5]{me22}, $\sqrt{M'}$ is an $S$-prime ideal. Since $M_1$ and $M_2$ are prime ideals, we have $\sqrt{M'} = M_1 \cap M_2 = M'$, so $M'$ is an $S$-prime ideal. Let $a \in M_1$ and $b \in M_2$. Then $ab \in M_1 \cap M_2 = M'$. Since $M'$ is $S$-prime, there exists $s \in S$ such that $sa \in M'$ or $sb \in M'$. If $sa \in M'$, then $sa \in M_2$. As $s \notin M_2$ and $M_2$ is prime, it follows that $a \in M_2$. Hence $M_1 \subseteq M_2$, and since $M_1$ and $M_2$ are maximal ideals, we get $M_1 = M_2$, a contradiction. If $sb \in M'$, then $sb \in M_1$. As $s \notin M_1$ and $M_1$ is prime, it follows that $b \in M_1$. Hence $M_2 \subseteq M_1$, and again maximality gives $M_1 = M_2$, a contradiction. Therefore $M_1 \cap M_2 = (0)$. Since $M_1 \neq M_2$ are maximal ideals, we have $M_1 + M_2 = R$. Hence, by the Chinese Remainder Theorem, $R \cong k_1 \times k_2$, where each $k_{i}=R/M_i$ is a field.  
		
		$(2)\Rightarrow(1)$ Suppose $R$ is an $S$-UN ring. Then, by Lemma \ref{i4}, $I$ is a strongly $S$-$n$-ideal. Now, by Lemma \ref{i5}, $I$ is an integral $S$-primary ideal. If $R \cong k_1 \times k_2$, where $k_1$ and $k_2$ are fields, then every proper ideal of $R$ is of the form $k_1 \times 0$ or $0 \times k_2$, and each such ideal is an integral $S$-primary ideal.
	\end{proof}
	
	We have a further characterization for rings of which all proper ideals disjoint from $S$ are integral $S$-primary.

	\begin{theorem}
		Let $R$ be a ring, $S\subseteq R$ be a multiplicative closed set. Assume that $R\ncong k_1\times k_2$ for any fields $k_1$ and $k_2$. Then the following statements are equivalent.
		\begin{enumerate}
			\item Every proper principal ideal $I$ of $R$ with $I\cap S=\emptyset$ is an integral $S$-primary ideal.
			
			\item Every proper ideal $I$ of $R$ with $I\cap S=\emptyset$ is an integral $S$-primary ideal.
			
			\item $R$ is an $S$-UN-ring.
		\end{enumerate}
	\end{theorem}
	
	\begin{proof}
		\noindent
		$(1)\Rightarrow(2)$. Let $I$ be a proper ideal of $R$ with $I\cap S=\emptyset$, and let $a,b\in R$ satisfy $ab\in I$. Since $(ab)\subseteq I$, we have $(ab)\cap S=\emptyset$. By hypothesis, $(ab)$ is an integral $S$-primary ideal. Hence there exists $s\in S$ such that either $sa\in(ab)\subseteq I$ or $sb\in\overline{(ab)}\subseteq\overline{I}$. Therefore proving that $I$ is an integral $S$-primary ideal.
		\vskip0.2cm
		\noindent
		$(2)\Rightarrow(3)$. Since every proper ideal of $R$ disjoint from $S$ is an integral $S$-primary ideal, by Theorem \ref{un1} implies that either $R$ is an $S$-UN-ring or $R\cong k_1\times k_2$, where $k_1$ and $k_2$ are fields. The second possibility is excluded by hypothesis. Hence $R$ is an $S$-UN-ring.
		\vskip0.2cm
		\noindent
		$(3)\Rightarrow(1)$. Let $I$ be a proper principal ideal of $R$ with $I\cap S=\emptyset$. Since $R$ is an $S$-UN-ring, by Lemma \ref{i4}~ implies that $I$ is a strongly $S$-$n$-ideal. Therefore, by Lemma \ref{i5}, $I$ is an integral $S$-primary ideal.
	\end{proof}
\begin{lem}
	\label{prop:int-s-primary-loc}
	Let $R$ be an integral domain, $S \subseteq R$ be a multiplicative set, and $I$ an ideal of $R$ disjoint from $S$. Then $I$ is integral $S$-primary if and only if $S^{-1}I$ is an integral primary ideal of $S^{-1}R$.
\end{lem}

\begin{proof}
	Assume first that $I$ is integral $S$-primary. Since $I\cap S=\emptyset$, we have $S^{-1}I\neq S^{-1}R$.
	Let $\alpha,\beta\in S^{-1}R$ satisfy $\alpha\beta\in S^{-1}I$. Write $\alpha=\frac{a}{s}$, $\beta=\frac{b}{t}$, where $a,b\in R$ and $s,t\in S$. Then $\frac{ab}{st}\in S^{-1}I$, so there exists $u\in S$ such that $uab\in I$. Since $I$ is integral $S$-primary, there exists $v\in S$ such that either $vua\in I$ or $vb\in\overline{I}$.
	In the first case, $\alpha=\frac{a}{s} =\frac{(vu)a}{(vu)s}\in S^{-1}I$. In the second case, using
	$\overline{S^{-1}I}=S^{-1}\overline{I}$, we obtain
	$\beta=\frac{b}{t} =\frac{vb}{vt} \in S^{-1}\overline{I}=\overline{S^{-1}I}$. Hence $S^{-1}I$ is integral primary in $S^{-1}R$. Conversely, suppose that $S^{-1}I$ is integral primary. Let $a,b\in R$ with
	$ab\in I$. Then $\frac{a}{1}\frac{b}{1}=\frac{ab}{1}\in S^{-1}I$. Since $S^{-1}I$ is integral primary, either $\frac{a}{1}\in S^{-1}I$ or $\frac{b}{1}\in\overline{S^{-1}I}=S^{-1}\overline{I}$. In the first case, there exists $s\in S$ such that $sa\in I$. In the second case, there exists $s\in S$ such that $sb\in\overline{I}$.
	Thus, whenever $ab\in I$, there exists $s\in S$ such that $sa\in I$ or $sb\in\overline{I}$. Therefore $I$ is integral $S$-primary.
\end{proof}

	\begin{theorem}
	\label{thm:S-primary-zero-dimensional}
	Let $R$ be an $S$-Noetherian ring such that every $S$-primary ideal
	of $R$ is integral $S$-primary. Then $S^{-1}R$ is a
	zero-dimensional ring.
\end{theorem}

\begin{proof}
	Since $R$ is $S$-Noetherian, the localization $S^{-1}R$ is
	Noetherian. Let $J$ be a primary ideal of $S^{-1}R$, and let $I=J\cap R=\{r\in R:r/1\in J\}$. Then $I\cap S=\emptyset$, since every element of $S$ becomes a unit in $S^{-1}R$ and $J$ is proper. Moreover, $I$ is $S$-primary: if
	$ab\in I$, then $\frac{a}{1}\frac{b}{1}=\frac{ab}{1}\in J$. Since $J$ is primary, either $a/1\in J$, which gives $sa\in I$ for some
	$s\in S$, or $(b/1)^m\in J$ for some $m\geq 1$, which gives
	$sb^m\in I$ for some $s\in S$. Thus $I$ is $S$-primary. By hypothesis, $I$ is integral $S$-primary. Hence, by Lemma~\ref{prop:int-s-primary-loc} , $S^{-1}I$
	is an integral primary ideal of $S^{-1}R$. Thus every primary ideal of $S^{-1}R$ is integral primary. Since $S^{-1}R$ is Noetherian, the stated theorem for Noetherian rings
	implies that $dim(S^{-1}R)=0$. Therefore $S^{-1}R$ is a zero-dimensional ring.
\end{proof}

\begin{theorem}[$S$-\textbf{Integral Primary Avoidance}]
	\label{thm:s-int-prim-avoid}
	Let $R$ be an $S$-Noetherian integral domain and let $I_1,I_2,\ldots,I_n$ be proper ideals of $R$, each disjoint from $S$, with at most two of the $I_i$'s not integral $S$-primary. Let $I$ be an ideal of $R$ disjoint from $S$. Suppose:
	\begin{enumerate}
		\item $I\subseteq\bigcup_{i=1}^n I_i$, i.e., there exists $s\in S$ such that $sI\subseteq\bigcup_{i=1}^n I_i$, and
		
		\item $I\cap\overline{I_i}\not\subseteq I\cap\overline{I_j}$ for all $i\neq j$, i.e., for every $s\in S$ there exists $a\in I\cap\overline{I_i}$ such that $sa\notin I\cap\overline{I_j}$.
		
	\end{enumerate}
	Then there exist $t\in S$ such that $tI\subseteq I_i$ for some $i\in\{1,\ldots,n\}$.
\end{theorem}

\begin{proof}
	We pass to the localization $S^{-1}R$ and apply
	\cite[Theorem 3.3.]{ka25}
	
	\medskip\noindent
	\textbf{Step 1: Setup.\\}
	We pass to the localization $S^{-1}R$ and apply
	\cite[Theorem 3.3]{ka25}. Set $\mathfrak{I}=S^{-1}I$, $\mathfrak{I}_k=S^{-1}I_k (k=1,\ldots,n)$. Since $I\cap S=\emptyset$ and $I_k\cap S=\emptyset$, all these ideals
	are proper ideals of $S^{-1}R$.
	
	\medskip\noindent
	\textbf{Step 2: At most two of the $\mathfrak{I}_k$'s are not
		integrally primary.\\}
	By Lemma~\ref{prop:int-s-primary-loc}, $I_k$ is integral $S$-primary $\iff$ $\mathfrak{I}_k=S^{-1}I_k$ is integrally primary in $S^{-1}R$. Hence at most two of the $\mathfrak{I}_k$'s are not integrally primary.
	
	\medskip\noindent
	\textbf{Step 3: $\mathfrak{I}\subseteq\bigcup_{k=1}^n\mathfrak{I}_k$.\\}
	By hypothesis~(i), there exists $s\in S$ such that $sI\subseteq\bigcup_{k=1}^n I_k$. Let $x/t\in\mathfrak{I}$, where $x\in I$ and $t\in S$. Then $sx\in I_k$ for some $k$, and therefore $\frac{x}{t}=\frac{sx}{st} \in S^{-1}I_k=\mathfrak{I}_k$. Thus
	$\mathfrak{I}\subseteq\bigcup_{k=1}^n\mathfrak{I}_k$.
	
	\medskip\noindent
	\textbf{Step 4: Pairwise non-containment of the relevant intersections.\\}
	As $\overline{\mathfrak{I}_k}
	=\overline{S^{-1}I_k}=S^{-1}\overline{I_k}$ and so $\mathfrak{I}\cap\overline{\mathfrak{I}_k}=S^{-1}(I\cap\overline{I_k})$. Fix $i\neq j$, and put $A=I\cap\overline{I_i}$, $B=I\cap\overline{I_j}$. Suppose, to the contrary, that $S^{-1}A\subseteq S^{-1}B$. Since $R$ is $S$-Noetherian, the ideal $A$ is $S$-finite. Hence there exist $s_0\in S$ and $a_1,\ldots,a_m\in A$ such that $s_0A\subseteq(a_1,\ldots,a_m)$.
	For each $k$, $\frac{a_k}{1}\in S^{-1}A\subseteq S^{-1}B$, so there exists $u_k\in S$ such that $u_ka_k\in B$. Let $u=u_1\cdots u_m\in S$. Then $u(a_1,\ldots,a_m)\subseteq B$, and therefore $us_0A\subseteq B$. Thus, for $s=us_0\in S$, $s(I\cap\overline{I_i})\subseteq I\cap\overline{I_j}$, contradicting hypothesis~(2). Hence, $\mathfrak{I}\cap\overline{\mathfrak{I}_i}
	\not\subseteq \mathfrak{I}\cap\overline{\mathfrak{I}_j}$ for all $i\neq j$.
	
	\medskip\noindent
	\textbf{Step 5: Apply the Integral Primary Avoidance Theorem.\\} 
	By Steps~1--4, all hypotheses of \cite[Theorem 3.3.]{ka25}
	are satisfied in
	$S^{-1}R$. Therefore, $\mathfrak{I}\subseteq\mathfrak{I}_i$ for some $i\in\{1,\ldots,n\}$. Thus $S^{-1}I\subseteq S^{-1}I_i$.

	\medskip\noindent
	\textbf{Step 6: Pull back to $R$.\\}
	Since $R$ is $S$-Noetherian, $I$ is $S$-finite. Hence there exist
	$s_0\in S$ and $x_1,\ldots,x_m\in I$ such that $s_0I\subseteq(x_1,\ldots,x_m)$. For each $k$, $\frac{x_k}{1}\in S^{-1}I\subseteq S^{-1}I_i$, so there exists $u_k\in S$ such that $u_kx_k\in I_i$. Set $u=u_1\cdots u_m\in S$. Then $u(x_1,\ldots,x_m)\subseteq I_i$, and consequently $us_0I\subseteq I_i$. Since $t=us_0\in S$, we obtain $tI\subseteq I_i$. This proves the theorem.
\end{proof}

	\section{On $S$-Dedekind Domains}
	We recall the classical theory of Dedekind domains, which will serve as the foundation for our $S$-generalisation.
	
	\begin{deff}\cite[Example 5.2.1]{fw16}
		A \emph{fractional ideal} of an integral domain $R$ with fraction field $K$ is a nonzero $R$-submodule $I \subseteq K$ such that there exists a nonzero $d \in R$
		with $dI \subseteq R$.
	\end{deff}
	
	\begin{rem}
		For any fractional ideal $I$ of $R$, we have $I \cdot I^{-1} \subseteq R$, where $I^{-1} = \{x \in K : xI \subseteq R\}$. A fractional ideal $I$ of $R$ is called \emph{invertible} if $I \cdot I^{-1} = R$.
	\end{rem}
	
	Next, we demonstrate the equivalent characterizations of Dedekind domains as follows.
	
	\begin{theorem}\cite[Chapter 9]{fm69}\label{d1} Let $R$ be an integral domain that is not a field. Then the following are
		equivalent:
		\begin{enumerate}
			\item $R$ is Noetherian, integrally closed, and every nonzero prime ideal of
			$R$ is maximal (equivalently, $\dim(R) = 1$).
			\item Every nonzero ideal of $R$ factors uniquely as a product of prime ideals.
			\item Every nonzero fractional ideal of $R$ is invertible.
			\item $R$ is Noetherian, and the localization at each maximal ideal is a discrete valuation ring.
		\end{enumerate}
		A domain satisfying these equivalent conditions is called a \emph{Dedekind domain}.
	\end{theorem}
	
	\begin{eg}
		\leavevmode
		\begin{enumerate}
			\item The ring of integers $\mathbb{Z}$ is a Dedekind domain. It is Noetherian (a PID),
			integrally closed, and its nonzero prime ideals are $(p)$ for primes $p$, each of which is maximal.
			
			\item The ring $\mathbb{Z}[\sqrt{-5}]$ is a Dedekind domain. It is the ring of integers
			of the number field $\mathbb{Q}(\sqrt{-5})$, hence integrally closed and Noetherian. Its Krull dimension is one. Although $\mathbb{Z}[\sqrt{-5}]$ is not a UFD (for instance, $6 = 2 \cdot 3 = (1+\sqrt{-5})(1-\sqrt{-5})$ gives two distinct
			element-factorisations), its \emph{ideals} factor uniquely into prime ideals, confirming it is Dedekind.
		\end{enumerate}
	\end{eg}
	\noindent
	Among the four equivalent characterizations of Dedekind domains in Theorem~\ref{d1}, we take characterization~(1) as our starting point for an $S$-generalisation:
	
	\medskip
	\begin{center}
		\textit{$R$ is Noetherian, integrally closed, and $\dim(R) \leq 1$.}
	\end{center}
	\medskip
	
	The natural $S$-version replaces the Noetherian hypothesis with its $S$-analogue.
	
	\begin{deff}
		\label{def:s-ded}
		Let $R$ be an integral domain, $S \subseteq R$ be a multiplicative set. We say that $R$ is an \emph{$S$-Dedekind domain} if:
		\begin{enumerate}
			\item $R$ is $S$-Noetherian,
			\item $R$ is integrally closed, and
			\item Every nonzero prime ideal $P$ of $R$ with $P \cap S = \emptyset$ is maximal.
		\end{enumerate}
	\end{deff}
	
	\begin{rem}
		When $S = \{1\}$, condition~(1) reduces to
		Noetherian. Thus, every classical Dedekind domain is an $S$-Dedekind domain for $S = \{1\}$.
	\end{rem}
	\noindent
	Our primary aim in this section is to develop $S$-analogues of the other three classical characterizations in Theorem~\ref{d1} for $S$-Dedekind
	domains. We first establish that the localisation of an $S$-Dedekind domain at $S$ is a classical Dedekind domain. This is the key bridge between $S$-Dedekind and
	classical Dedekind theory.
	
	\begin{theorem}
		\label{thm:loc-ded}
		If $R$ is an $S$-Dedekind domain, then $S^{-1}R$ is a Dedekind domain.
	\end{theorem}
	
	\begin{proof}
		We verify the three conditions of Definition~\ref{def:s-ded} for $S^{-1}R$.
		
		\medskip\noindent
		\textbf{(1) $S^{-1}R$ is Noetherian.}
		
		Let $\mathfrak{J}$ be any ideal of $S^{-1}R$. Every ideal of $S^{-1}R$ is of the
		form $S^{-1}I$ for some ideal $I$ of $R$. Since $R$ is $S$-Noetherian, there
		exist $s \in S$ and a finitely generated ideal $J = (r_1, \ldots, r_n) \subseteq
		R$ such that $sI \subseteq J \subseteq I$. Localising at $S$: since $s \in S$,
		$s$ is a unit in $S^{-1}R$, so
		\[
		S^{-1}I = s^{-1} \cdot s \cdot S^{-1}I
		= s^{-1} S^{-1}(sI)
		\subseteq s^{-1} S^{-1}J
		= S^{-1}J.
		\]
		Also $J \subseteq I$ gives $S^{-1}J \subseteq S^{-1}I$. Hence
		$S^{-1}I = S^{-1}J$, which is generated by $r_1/1, \ldots, r_n/1$ in $S^{-1}R$.
		Therefore every ideal of $S^{-1}R$ is finitely generated, so $S^{-1}R$ is
		Noetherian.
		
		\medskip\noindent
		\textbf{(2) $S^{-1}R$ is integrally closed.}
		
		Let $x\in S^{-1}R = K$ (the fraction field of $R$, since $S$ consists of nonzero divisors) satisfy a monic polynomial over $S^{-1}R$:
		\[
		x^n + \frac{a_{n-1}}{s_{n-1}} x^{n-1} + \cdots + \frac{a_0}{s_0} = 0,
		\quad a_i \in R,\ s_i \in S.
		\]
		Let $s = s_0 s_1 \cdots s_{n-1} \in S$. Multiplying through by appropriate powers
		of $s$, we obtain a monic polynomial with coefficients in $R$ satisfied by $sx$
		(after a suitable substitution $y = sx$). Since $R$ is integrally closed, $sx \in
		R$, hence $x = (sx)/s \in S^{-1}R$. Therefore $S^{-1}R$ is integrally closed.
		
		\medskip\noindent
		\textbf{(3) Every nonzero prime of $S^{-1}R$ is maximal.}
		
		There is a one-to-one correspondence between prime ideals of $S^{-1}R$ and prime
		ideals of $R$ disjoint from $S$, given by
		\[
		\mathfrak{p} \longmapsto \mathfrak{p} \cap R,
		\qquad
		P \longmapsto S^{-1}P, \quad P \cap S = \emptyset.
		\]
		By condition~(3) of Definition~\ref{def:s-ded}, every nonzero prime $P$ of $R$
		with $P \cap S = \emptyset$ is maximal in $R$. Under the correspondence above,
		maximality of $P$ in $R$ (among primes disjoint from $S$) translates to
		maximality of $S^{-1}P$ in $S^{-1}R$. Hence every nonzero prime of $S^{-1}R$ is
		maximal.
		
		\medskip
		Combining (1), (2), and (3), we conclude that $S^{-1}R$ is a Dedekind domain.
	\end{proof}
The following result establishes a correspondence between integral \(S\)-primary ideals and \(S\)-prime ideals in an \(S\)-Dedekind domain.
	\begin{theorem}
	\label{prop:S-dedekind-integral-S-primary}
	Let $R$ be an $S$-Dedekind domain and let $I$ be an ideal of $R$
	such that $I\cap S=\emptyset$. Then $I$ is integral $S$-primary if and
	only if $I$ is an $S$-prime ideal of $R$.
\end{theorem}

\begin{proof}
	By Lemma~\ref{prop:int-s-primary-loc}, $I$ is integral $S$-primary $\iff$ $S^{-1}I$ is integral primary in $S^{-1}R$. Since $R$ is an $S$-Dedekind domain, $S^{-1}R$ is a Dedekind domain. Hence, by the characterization of integral primary ideals in a
	Dedekind domain, $S^{-1}I$ is integral primary in $S^{-1}R$ $\iff$ $S^{-1}I$ is prime in $S^{-1}R$. Finally, the standard localization criterion gives $S^{-1}I$ is prime in $S^{-1}R \iff$ $I$ is $S$-prime. Combining these equivalences, we obtain $I$ is integral $S$-primary $\iff$ $I$ is $S$-prime.
\end{proof}

	\noindent
	\textbf{Acknowledgement:} The first author would like to express his sincere gratitude to the Department of Mathematics, IISER Bhopal, for the opportunity to interact with the faculty and researchers during his visit.
	
	\noindent
	\textbf{Conflict of Interest Statement:} The authors declare that they have no conflict of interest.\\
	\textbf{Funding:} The authors did not receive any specific funding for this work.\\
	\textbf{Data Availability:} No datasets were generated or analysed during the current study.

\end{document}